\documentclass[libertinus]{article}

\usepackage{zharticle}
\usepackage{graphicx,amsmath,amsfonts,verbatim}

\numberwithin{equation}{section}
\allowdisplaybreaks

\newcommand{\ones}{{\bf 1{}}}  % vector with all components one
\newcommand{\reals}{{\bf R{}}}  % real numbers
\newcommand{\symms}{{\bf S{}}}  % symmetric matrices
\newcommand{\diag}{\mathop{\bf diag}}  % diagonal matrix
\newcommand{\cl}{\mathop{\bf cl}}  % closure
\newcommand{\norm}[1]{{\lVert #1 \rVert}}  % norm
\newcommand{\dset}{{\cal D{}}}  % feasible set
\newcommand{\cK}{{\cal K{}}}  % cone

\newcommand{\cf}{{\rmfamily\itshape cf.}}
\newcommand{\eg}{{\rmfamily\itshape e.g.}}
\newcommand{\ie}{{\rmfamily\itshape i.e.}}
\newcommand{\etal}{{\rmfamily\itshape et~al.}}

\newcommand{\morew}{\textsc{Morew}}
\newcommand{\code}[1]{\texttt{#1}}

\usepackage{lipsum}

\usepackage[colorlinks]{hyperref}

\usepackage{listings}
\usepackage{xcolor}

\definecolor{codegreen}{rgb}{0,0.6,0}
\definecolor{codegray}{rgb}{0.5,0.5,0.5}
\definecolor{codepurple}{rgb}{0.58,0,0.82}
\definecolor{backcolour}{rgb}{0.95,0.95,0.98}

\lstdefinestyle{zhstyle}{
    backgroundcolor=\color{backcolour},
    commentstyle=\color{codegreen},
    keywordstyle=\color{magenta},
    numberstyle=\tiny\color{codegray},
    stringstyle=\color{codepurple},
    basicstyle=\ttfamily\small,
    breakatwhitespace=false,
    breaklines=true,
    captionpos=b,
    keepspaces=true,
    numbers=left,
    numbersep=5pt,
    showspaces=false,
    showstringspaces=false,
    showtabs=false,
    tabsize=2,
}
\lstdefinestyle{zhoutput}{
    style=zhstyle,
    backgroundcolor=\color{black!3},
    basicstyle=\ttfamily\small\color{black},
    keywordstyle=\color{black},
    commentstyle=\color{black},
    stringstyle=\color{black},
    numbers=none,
    frame=l,
    rulecolor=\color{black},
    framerule=0.5pt,
}
\lstdefinelanguage{zhlean}{
  sensitive=true,
  alsoletter={_'?!\#},
  morekeywords={module,prelude,import,public,private,protected,meta,unsafe,
    partial,noncomputable,nonrec,def,abbrev,theorem,opaque,axiom,example,
    inductive,coinductive,structure,class,extends,instance,deriving,where,
    mutual,namespace,section,end,variable,universe,include,omit,open,export,
    hiding,renaming,scoped,local,attribute,set_option,initialize,
    builtin_initialize,Type,Prop,Sort,fun,forall,let,let',have,have',letI,
    haveI,let_fun,exists,rec,mut,match,with,nomatch,nofun,if,then,else,do,for,in,
    while,until,unless,break,continue,return,try,catch,finally,by,calc,show,
    from,suffices,sorry,admit,termination_by,termination_by?,decreasing_by,
    partial_fixpoint,syntax,macro,macro_rules,elab,elab_rules,
    declare_syntax_cat,notation,prefix,postfix,infix,infixl,infixr,
    \#check,\#check_failure,\#eval,\#eval!,\#print,\#reduce,\#synth,\#guard_msgs},
  morekeywords={intro,intros,rintro,rintro?,rcases,rcases?,obtain,apply,apply?,
    exact,exact?,refine,refine',assumption,contradiction,exfalso,constructor,
    constructor!,left,right,rfl,rfl',rw,rw?,rwa,rewrite,erw,simp,simp?,simp!,
    simp?!,simpa,simpa?,simpa!,simpa?!,simp_all,simp_all?,simp_all!,simp_all?!,
    dsimp,dsimp?,dsimp!,dsimp?!,only,using,using!,at,change,generalize,generalizing,
    cases,induction,fun_induction,fun_cases,case,case',next,rename,rename_i,
    revert,clear,subst,subst_vars,specialize,replace,unfold,delta,split,congr,conv,
    ext,ext1,funext,injection,injections,trivial,decide,native_decide,omega,
    grind,grind?,bv_decide,bv_decide?,all_goals,any_goals,focus,first,solve,
    repeat,repeat',try?,done,skip,classical,infer_instance,show_term,symm,ac_rfl,
    ac_nf,norm_cast,push_cast,assumption_mod_cast,exact_mod_cast,apply_mod_cast,
    rw_mod_cast,solve_by_elim,apply_rules,apply_assumption,by_cases},
  morekeywords={lemma,aesop,aesop?,choose,choose!,congrm,continuity,continuity?,
    contrapose,contrapose!,convert,convert!,convert_to,convert_to!,field_simp,
    fin_cases,fun_prop,gcongr,
    interval_cases,linear_combination,linarith,linarith!,linarith?,linarith?!,
    measurability,measurability?,nlinarith,nlinarith!,norm_num,norm_num1,polyrith,
    positivity,push_neg,ring,ring!,ring_nf,ring_nf!,simp_rw,tauto,trans,use,use!,
    by_contra,by_contra!},
  morekeywords={reformulation,problem,minimize,maximize,subject,to,
    substitute,epigraph,hypograph,as,conic,qconic,nlp,derive,remove,
    restrict,via,certificate},
  morecomment=[l]{--},
  literate=
    {ℝ}{{$\mathbb{R}$}}1
    {₊}{{$_+$}}1
    {→}{{$\to$}}1
    {←}{{$\leftarrow$}}1
    {≤}{{$\leq$}}1
    {≥}{{$\geq$}}1
    {∑}{{$\sum$}}1
    {∈}{{$\in$}}1
    {∧}{{$\land$}}1
    {ᵥ}{{$_v$}}1
    {⟨}{{$\langle$}}1
    {⟩}{{$\rangle$}}1
    {↔}{{$\leftrightarrow$}}1
    {∀}{{$\forall$}}1
    {∃}{{$\exists$}}1
    {×}{{$\times$}}1
    {•}{{$\bullet$}}1
    {·}{{$\cdot$}}1
    {⁻¹}{{$^{-1}$}}2
}

\title{Morew: A Lean-embedded Rewriting System for Mathematical Optimization}
\author[1,2]{Hao Zhu}
\author[1,2]{Joschka Boedecker}
\affil[1]{IMBIT//BrainLinks-BrainTools}
\affil[2]{Department of Computer Science, University of Freiburg}

\begin{document}
\maketitle

\begin{abstract}
    \morew{} is a domain specific language embedded in Lean for verified reformulation of mathematical optimization problems.
    It allows users to express optimization problems in a natural, human-readable syntax that closely follows mathematical notation.
    An extensible set of rewriting operations then can be used to transform these problems and generates machine-checked proofs of equivalence.
    This rewriting system helps researchers and practitioners explore different reformulation strategies with formal correctness guarantees.
    \morew{} is fully open-source under the Apache 2.0 license, with code, documentation, and examples available at \url{https://github.com/dxogrp/morew}.
\end{abstract}

\newpage
\tableofcontents
\newpage

\section{Introduction}
This paper deals with the symbolic modeling and \emph{transformation} of one mathematical optimization problem into another while preserving the original problem's properties, such as feasibility and optimality~\cite{liberti2009reformulations}.
Formally, the underlying mathematical procedure can be expressed as
\begin{equation}\label{eq:prob_rw}
    \begin{array}{ll}
        \mbox{minimize} & f_P(x)\\
        \mbox{subject to} & x \in \dset_P
    \end{array}\quad\iff\quad
    \cdots\quad\iff\quad
    \begin{array}{ll}
        \mbox{minimize} & f_Q(\tilde{x})\\
        \mbox{subject to} & \tilde{x} \in \dset_Q.
    \end{array}
\end{equation}
where $x \in \reals^n$, $f_P \colon \reals^n \to \reals$, and $\dset_P \subseteq \reals^n$ are the variable, objective function, and constraint set of the original problem $P$, while $\tilde{x} \in \reals^m$, $f_Q \colon \reals^m \to \reals$, and $\dset_Q \subseteq \reals^m$ are the corresponding objects of the transformed problem $Q$.
The problem transformations in (\ref{eq:prob_rw}) are also referred to as \emph{reformulations}, \emph{reductions}, or \emph{rewrites}.
We will use these terms interchangeably in this paper, and we hope that this will not cause confusion.

\subsection{Prior and related work}
In the next several paragraphs we briefly review prior work on symbolic modeling, automated reformulation, and formal verification of optimization problems.

\paragraph{Symbolic modeling and canonicalization.}
Domain specific languages (DSLs) for mathematical optimization allow users to express problems in a human-readable syntax that is close to mathematical notation and automate their conversion into forms accepted by numerical solvers.
MathOptInterface provides bridges between equivalent constraint representations~\cite{legat2022mathoptinterface}.
ROSE supports symbolic reformulations of nonlinear and mixed-integer optimization problems~\cite{liberti2009computational}.
For convex optimization, disciplined convex programming (DCP)~\cite{grant2006disciplined}, as implemented, \eg, in CVXPY~\cite{diamond2016cvxpy}, provides rules for constructing convex expressions and recognizing problem structure.
Graph implementations~\cite{grant2008graph} represent convex functions through their epigraphs and provide a systematic basis for conic reformulations.
The rewriting system introduced by Agrawal~\etal~\cite{agrawal2018rewriting} organizes canonicalization as modular reductions and includes operations for recovering solutions of the original problem.
These ideas have recently been extended to smooth nonlinear problems~\cite{cederberg2026disciplined}.
Interested readers may refer to Zhang~\etal~\cite{zhang2026cvxpy} and Zhu and Boedecker~\cite{zhu2026disciplined} for more details and recent developments in the direction of disciplined optimization.

\paragraph{Verified optimization reformulations.}
Formal verification has also been applied to optimization reformulations.
CvxLean, introduced by Bentkamp~\etal~\cite{bentkamp2023verified}, provides a Lean framework for specifying optimization problems and applying certified DCP-compliant reductions.
Fern\'{a}ndez Mir~\etal~\cite{fernandez2024transforming} further automate the search for transformations into DCP form and reconstruct their correctness proofs in Lean.
In constraint programming, LeanCSP~\cite{manrique2026leancsp} proves equivalence, equisatisfiability, and symmetry-breaking properties for parameterized problem families.
It also checks solver certificates for individual instances, so that both reformulations and satisfiability or unsatisfiability results can be verified in Lean.

\paragraph{AI-assisted modeling and verification.}
Recent work has also explored the use of artificial intelligence (AI) assistants, in particular, large language models (LLMs), to construct optimization formulations and generate modeling code~\cite{ahmaditeshnizi2024optimus,astorga2025autoformulation,shi2026automated}.
In this context, verifying the generated mathematical results, models, and algorithms is essential to their reliable use.
FLARE~\cite{robbins2026flare} uses LLM agents and Lean to verify proposed mixed-integer linear reformulations, while SOVER~\cite{bhattacharyya2026sover} combines LLM-proposed mappings with checks based on satisfiability modulo theories.
Danzinger and Musliu~\cite{danzinger2026suggestions} use Lean to verify the redundancy of constraints proposed by LLMs for MiniZinc models.

\subsection{Contributions}
Optimization DSLs like CVXPY guarantee properties such as convexity but implement reformulations without machine-checked correctness proofs.
Formal frameworks like CvxLean address this issue but offer limited flexibility for tasks such as rewriting selected subexpressions, combining transformations, and comparing across different target formulations (see \S\ref{sec:conic_reformulations} and \S\ref{sec:paths} for some examples).
Finally, despite the promise of AI-assisted modeling, it calls for a shared interface with a common syntax and precise semantics, enabling users and AI tools to construct, understand, and revise optimization models together.

As a result of these observations, following the ideas of DSLs for disciplined optimization, here we introduce \morew{}, a DSL embedded in Lean for specifying optimization problems and constructing certified reformulations.
Users direct the transformations through short scripts and can inspect intermediate formulations, while the system generates and composes equivalence certificates for the individual steps.
These certificates provide feasible point maps and objective comparisons that support the transfer of feasibility and global optimality between problems.
We provide extensible constraint representations that make mathematical identities available as reusable rewrite rules and theorems, together with commands for certifying conic, quadratic conic, and smooth nonlinear target formulations.
We illustrate these ideas through examples that demonstrate the construction of these formulations, the exploration of alternative reduction paths, and the verification of additional rewrite rules.
\morew{} is implemented in Lean 4 and is fully open-source under the Apache 2.0 license, with code, documentation, and examples available at
\begin{quote}
    \url{https://github.com/dxogrp/morew}.
\end{quote}

We should also note that \morew{} is \emph{not} intended to be a numerical solver, but a tool for symbolic manipulation and formal verification of optimization reformulations.
In particular, our goal here is to complement numerical solvers by helping users express, inspect, and reuse mathematical derivations, with formal guarantees that the resulting formulations preserve the original problem under the stated assumptions.

\subsection{Outline}
The rest of this paper is organized as follows.
In \S\ref{sec:modeling} we introduce the basic syntax of \morew{} for modeling and rewriting optimization problems, along with equivalence certificates, supported target formulations, and extensible constraint representations.
In \S\ref{sec:applications} we present examples of conic reformulations, alternative reduction paths, and the verification of reusable rewrite rules.
We conclude the paper in \S\ref{sec:conclusion} with a summary and discussion of potential applications.

\section{Problem modeling and transformations}\label{sec:modeling}
In this section we introduce the general syntax of \morew{}.
A \morew{} derivation starts with an optimization problem and applies a sequence of transformations chosen by the user.
Each step produces a new problem together with a proof relating it to its predecessor.

\subsection{Problem declarations}
We consider the following scalar optimization problem as an example:
\begin{equation}\label{prob:min_exp}
    \begin{array}{ll}
        \mbox{minimize} & \exp x\\
        \mbox{subject to} & a \leq x
    \end{array}
\end{equation}
where $x \in \reals$ is the optimization variable and $a \in \reals$ is a given parameter.
To specify this problem in \morew{}, we first import the \morew{} library and open the namespace.
\begin{lstlisting}[language=zhlean]
import Morew.Reformulation

open Morew
noncomputable section
\end{lstlisting}
Declaration of the problem (\ref{prob:min_exp}) is then written as follows:
\begin{lstlisting}[language=zhlean]
def minExp (a : ℝ) :=
  problem (x : ℝ)
    let cost := Real.exp x
    minimize cost
    subject to lower : a ≤ x
\end{lstlisting}
The argument $a$ is fixed data so is declared outside \code{problem} as a parameter, while the binder after \code{problem} introduces the optimization variable.
The (optional) local name \code{cost} identifies the objective expression, while \code{lower} names its constraint.

\morew{} accepts ordinary Lean functions and predicates in these positions.
It is also possible to declare a maximization problem using the keyword \code{maximize}, and to use multiple variable binders to describe larger decision spaces.

The command \code{\#printp} can be used to display a problem modeled in \morew{}.
For example, \code{\#printp minExp} produces the following output:
\begin{lstlisting}[language=zhlean,style=zhoutput]
problem (x : ℝ)
  let cost := Real.exp x
  minimize cost
  subject to
    lower : a ≤ x
\end{lstlisting}
In this case, the output is essentially the same as the problem declaration we wrote above, while we will see later that this command can be very useful for inspecting the results after applying (several steps of) problem transformations.
Note that the native Lean command \code{\#print minExp} instead displays the elaborated definition, \ie, a function of the problem data \code{a} that returns a \code{Problem} structure.
Its fields \code{objective} and \code{feasible} specify the objective function and the predicate defining the feasible set, respectively.

\subsection{Reduction syntax}
Suppose we want to apply the epigraph reformulation~\cite[page 134]{boyd2004convex} to the problem (\ref{prob:min_exp}).
Let $t \in \reals$ be the epigraph variable and consider the following equivalent problem:
\begin{equation}\label{prob:min_exp_epi}
    \begin{array}{ll}
        \mbox{minimize} & t\\
        \mbox{subject to} & a \leq x\\
                          & \exp x \leq t
    \end{array}
\end{equation}
where the optimization variables are $x, t \in \reals$.
The two problems are equivalent in the following sense:
Every feasible point $x$ of~(\ref{prob:min_exp}) maps to a feasible pair $(x, \exp x)$ of~(\ref{prob:min_exp_epi}) with the same objective value.
Conversely, every feasible pair $(x, t)$ of~(\ref{prob:min_exp_epi}) yields a feasible point $x$ of~(\ref{prob:min_exp}) with an objective value no greater than $t$, since $\exp x \leq t$.
The two problems (\ref{prob:min_exp}) and (\ref{prob:min_exp_epi}) therefore share the same optimal value.
(We will see later in \S\ref{sec:certificates} regarding how \morew{} formally defines equivalence between problems.)

In \morew{}, the transformation, or reduction, from (\ref{prob:min_exp}) to (\ref{prob:min_exp_epi}) can be expressed as follows.
\begin{lstlisting}[language=zhlean]
variable (a : ℝ)

reformulation minExpEpi : (minExp a) := by
  epigraph t as epiBound
\end{lstlisting}
The command \code{reformulation} introduces a new problem \code{minExpEpi} that is derived from the original problem \code{minExp a}.
The keyword \code{by} indicates that the following block contains a sequence of rewriting steps.
In this example, there is only one step of rewriting, \ie, the command \code{epigraph}, which introduces the new epigraph variable \code{t} and names the new constraint $\exp x \leq t$ as \code{epiBound}.
Calling \code{\#printp minExpEpi} now produces the following output:
\begin{lstlisting}[language=zhlean,style=zhoutput]
problem (x t : ℝ)
  let cost := Real.exp x
  minimize t
  subject to
    lower : a ≤ x
    epiBound : cost ≤ t
\end{lstlisting}
Equivalence of the two problems is certified by the theorem, or certificate, \code{minExpEpi.equiv}:
\begin{lstlisting}[language=zhlean]
example : GlobalEquiv (minExp a) (minExpEpi a) := minExpEpi.equiv a
\end{lstlisting}
where the declaration of each involved object will be explained in more detail in \S\ref{sec:certificates}.

\subsubsection{Subexpressions}
The same operation can introduce a bound on a selected subexpression.
As an example, consider the problem given by
\begin{equation}\label{prob:min_exp_plus_quad}
    \begin{array}{ll}
        \mbox{minimize} & \exp x + \lambda x^2
    \end{array}
\end{equation}
with variable $x \in \reals$ and parameter $\lambda \geq 0$.
We could introduce two epigraph variables $t, s \in \reals$ to bound $\exp x$ and $x^2$, respectively, yielding the equivalent problem
\begin{equation}\label{prob:min_exp_plus_quad_epi}
    \begin{array}{ll}
        \mbox{minimize} & t + \lambda s\\
        \mbox{subject to} & \exp x \leq t\\
                          & x^2 \leq s
    \end{array}
\end{equation}
with variables $x, t, s \in \reals$.
This reformulation is specified in \morew{} by the following code snippet.
\begin{lstlisting}[language=zhlean]
def expPlusSq (lam : ℝ) :=
  problem (x : ℝ)
    minimize Real.exp x + lam * x ^ 2

variable (lam : ℝ) (hlam : 0 ≤ lam)

reformulation expPlusSqEpi : (expPlusSq lam) := by
  epigraph t at (Real.exp x) as epiExp
  epigraph s at (x ^ 2) as epiQuad
\end{lstlisting}
Note that \morew{} uses the hypothesis \code{hlam} declared in the surrounding context to justify the second epigraph reformulation.

For this example problem (\ref{prob:min_exp_plus_quad}), after the two epigraph form rewrites, calling the print command \code{\#printp expPlusSqEpi} yields:
\begin{lstlisting}[language=zhlean,style=zhoutput]
problem (x t s : ℝ)
  minimize t + lam * s
  subject to
    epiExp : Real.exp x ≤ t
    epiQuad : x ^ 2 ≤ s
\end{lstlisting}
which gives us the expected mathematical formulation (\ref{prob:min_exp_plus_quad_epi}).

\subsubsection{Additional commands}\label{sec:reform_command}
More generally, the \code{epigraph t} command replaces a selected expression $f(x)$ by a new variable $t$ and adds $f(x) \leq t$.
The expression may occur in the objective or in a named constraint, selected using the \code{at} and \code{in} clauses.
\morew{} verifies the conditions required for certifying problem equivalence.

In addition, \morew{} provides a number of other reformulation operations.
The following list summarizes some of the additional commands.
\begin{itemize}
  \item \code{hypograph t}: Introduces a new variable $t$, replaces an expression $f(x)$ by $t$, and adds the constraint $t \leq f(x)$.
    It applies to the entire maximization objective by default and accepts the same \code{at} and \code{in} clauses.
  \item \code{substitute}: Changes variables through a parameterization covering the feasible source values.
    For example, the substitution $x = \phi(u)$ is permitted when \morew{} can verify that every feasible source value of $x$ lies in the image of $\phi$.
    The objective and constraints are then rewritten using $x = \phi(u)$.
  \item \code{derive}: Adds a constraint implied by the current constraints.
  \item \code{remove}: Removes a constraint implied by the remaining constraints.
  \item \code{restrict}: Adds a condition using a certified map that sends every feasible point to another feasible point satisfying the new condition, with an objective at least as good.
    For example, when minimizing $f(x) = x^2$ over $[-1,1]$, the map $x \mapsto |x|$ takes every feasible point into $[0,1]$ and satisfies $f(|x|) = f(x)$.
    Thus, adding $x \geq 0$ preserves every attainable objective value and hence the optimal value.
    More generally, for minimization, the map must not increase the objective; for maximization, it must not decrease it.
\end{itemize}
As in the \code{epigraph} command, each reformulation step here records its mathematical justification in a certificate relating the source and transformed problems.
The next subsection explains these certificates, while further examples of the commands are provided in later sections.

\subsection{Certificates}\label{sec:certificates}
\morew{} verifies each reformulation step by generating a certificate of (global) \emph{equivalence} between the source and transformed problems.
Specifically, let $P$ and $Q$ be two minimization problems with objective functions $f_P$ and $f_Q$, and let $\dset_P$ and $\dset_Q$ denote the feasible sets of $P$ and $Q$, respectively.
A global equivalence consists of feasible point maps $F \colon \dset_P \to \dset_Q$ and $G \colon \dset_Q \to \dset_P$ such that
\begin{equation}\label{eq:global_equiv}
    f_Q(F(x)) \leq f_P(x)\quad \mbox{and}\quad f_P(G(y)) \leq f_Q(y)
\end{equation}
for all $x \in \dset_P$ and $y \in \dset_Q$.
This relation is recorded in \morew{} as \code{GlobalEquiv P Q}.
In particular, each direction in (\ref{eq:global_equiv}) is a \code{GlobalImprovement} certificate, which consists of a feasible point map and a proof of the corresponding objective inequality.

As a simple example, for the the epigraph reformulation considered in the problems (\ref{prob:min_exp}) and (\ref{prob:min_exp_epi}), we have $F(x) = (x, \exp x)$ and $G(x, t) = x$.
The generated certificate \code{minExpEpi.equiv a} contains these maps and their proofs of the inequalities in (\ref{eq:global_equiv}).
In particular, its \code{forward} and \code{backward} components expose the two directions, while \code{backward.\allowbreak{}map} recovers a feasible point of the original problem.

The inequalities in (\ref{eq:global_equiv}) ensures that the two problems $P$ and $Q$ have the same optimal value.
To see this, let $y^\star$ be an optimal point of $Q$, then for all feasible $x$ of $P$, we have
\begin{equation*}
    f_P(G(y^\star)) \leq f_Q(y^\star) \leq f_Q(F(x)) \leq f_P(x),
\end{equation*}
so $G(y^\star)$ is an optimal point of $P$ with optimal value $f_P(G(y^\star)) = f_Q(y^\star)$, \ie, the two problems share the same optimal value.
Note that the relation (\ref{eq:global_equiv}) is transitive, \ie, if $P$ is equivalent to $Q$ and $Q$ is equivalent to $R$ by (\ref{eq:global_equiv}), then $P$ is also equivalent to $R$.
Consequently, we can conclude that any two problems in a chain of reformulations have the same optimal value.
This is recorded in \morew{} as \code{GlobalEquiv.trans}, \ie, if \code{e} relates $P$ to $Q$ and \code{d} relates $Q$ to $R$, then \code{e.trans d} relates $P$ to $R$ by composing the maps in each direction.
This operation combines certificates for successive reformulations (\eg, that transform (\ref{prob:min_exp_plus_quad}) to (\ref{prob:min_exp_plus_quad_epi})) into a certificate relating the original problem to the final formulation.

As an example of using such equivalence certificates, we illustrate the idea of transferring an optimality proof from a reduction to the original problem.
For the epigraph problem (\ref{prob:min_exp_epi}), the point $(a, \exp a)$ is optimal since for all feasible $(x,t)$ we have $\exp a \leq \exp x \leq t$.
The following code snippet first proves this statement and then uses the equivalence certificate \code{minExpEpi.equiv a} to establish that $x = a$ is optimal for the original problem (\ref{prob:min_exp}).
\begin{lstlisting}[language=zhlean]
theorem minExp_optimum :
    (minExp a).IsGlobalOptimum ⟨a, le_rfl⟩ := by
  let z : FeasiblePoint (minExpEpi a) := ⟨(a, Real.exp a), by
    change a ≤ a ∧ Real.exp a ≤ Real.exp a
    exact ⟨le_rfl, le_rfl⟩⟩
  have hz : (minExpEpi a).IsGlobalOptimum z := by
    intro w
    change Real.exp a ≤ w.val.2
    exact (Real.exp_le_exp.mpr w.property.1).trans w.property.2
  have h := (minExpEpi.equiv a).map_isGlobalOptimum_backward hz
  exact h
\end{lstlisting}
In \morew{}, \code{FeasiblePoint P} pairs a point with a proof that it satisfies the constraints of \code{P}; \code{val} and \code{property} select the point and its feasibility proof, respectively.
For a feasible point \code{z}, the proposition \code{P.IsGlobalOptimum z} states that \code{z} is globally optimal for \code{P}.
Here, the user constructs the feasible epigraph point \code{z} with variables $(a,\exp a)$ and supplies its optimality proof \code{hz}.
The theorem \code{map\_isGlobalOptimum\_backward} transfers this proof through the certificate's backward map to produce \code{h}, which establishes optimality of the recovered point $x=a$ for the original problem.
The final line, \code{exact h}, completes the proof.

\subsection{Target formulations}\label{sec:target_form}
A user may continue a derivation until the problem has a form suited to a numerical method.
\morew{} provides three commands for certifying target structure.
The following formulations use a variable $x \in \reals^n$ and minimization as examples, while maximization is handled similarly.
\begin{itemize}
    \item \code{conic}: An affine objective with affine cone constraints:
        \begin{equation}\label{prob:conic}
            \begin{array}{ll}
                \mbox{minimize} & c^T x + d\\
                \mbox{subject to} & Ax + b \in \cK
            \end{array}
        \end{equation}
        where $A \in \reals^{m \times n}$, $b \in \reals^m$, $c \in \reals^n$, $d \in \reals$, and $\cK \subseteq \reals^m$ is a product of convex cones.
    \item \code{qconic}: A convex quadratic objective with affine cone constraints:
        \begin{equation}\label{prob:qconic}
            \begin{array}{ll}
                \mbox{minimize} & (1/2) x^T P x + c^T x + d\\
                \mbox{subject to} & Ax + b \in \cK
            \end{array}
        \end{equation}
        where $P \in \symms_+^n$ is a symmetric positive semidefinite matrix and the remaining data are as above.
        Note that for maximization, the objective must be concave, corresponding to $-P \in \symms_+^n$ in the same quadratic expression.
    \item \code{nlp}: A smooth nonlinear objective with scalar inequality and equality constraints:
        \begin{equation}\label{prob:nlp}
            \begin{array}{ll}
                \mbox{minimize} & f_0(x)\\
                \mbox{subject to} & f_i(x) \leq 0,\quad i=1,\ldots,m\\
                                  & h_i(x) = 0,\quad i=1,\ldots,p
            \end{array}
        \end{equation}
        where $f_i$ and $h_i$ are twice continuously differentiable on a common open set $U \subseteq \reals^n$ containing every feasible point.
        Note that no convexity assumptions are required here, \ie, the target formulation is allowed to be nonconvex.
\end{itemize}
When used as the terminal command of \code{reformulation}, each of these commands certifies the complete target problem formulation and finishes the reformulation script.
Specifically, each command scans the whole problem, verifies the objective expression, rewrites supported constraints, constructs the corresponding mathematical data, and proves that these data represent the target formulation.
(The concrete constraint representations used in these rewrites are described in \S\ref{sec:constr_rep}.)
In addition to the global equivalence certificate, each terminal command generates a proof of \code{IsConic}, \code{IsQuadConic}, or \code{IsSmoothNLP} for the resulting problem, respectively, certifying that it has the desired structure.

When used as intermediate steps, on the other hand, \code{conic at name} and \code{nlp at name} replace a named constraint by an equivalent conic or smooth representation, respectively, while allowing further reformulation steps.

\subsubsection{Supported cone types}
Currently, for the \code{conic} and \code{qconic} paths, \morew{} supports the following cone types:
\begin{itemize}
    \item The zero cone $\{0\} \subseteq \reals^n$, used to represent linear (or affine) equality constraints.
    \item The nonnegative orthant $\reals_+^n = \{z \in \reals^n \mid z_i \geq 0,\ i=1,\ldots,n\}$, used to represent affine inequality constraints.
    \item The second-order cone
        \begin{equation*}
            \cK_{\mathrm{soc}}^n = \{(t,z) \in \reals \times \reals^n \mid \norm{z}_2 \leq t\}.
        \end{equation*}
    \item The rotated second-order cone
        \begin{equation*}
            \cK_{\mathrm{rsoc}}^n = \{(u,v,z) \in \reals^2 \times \reals^n \mid u \geq 0,\ v \geq 0,\ \norm{z}_2^2 \leq 2uv\}.
        \end{equation*}
    \item The positive semidefinite cone
        \begin{equation*}
            \symms_+^n = \{Z \in \symms^n \mid Z \succeq 0\},
        \end{equation*}
        where $\symms^n$ is the set of symmetric $n \times n$ matrices.
    \item The exponential cone
        \begin{equation*}
            \begin{aligned}
                \cK_{\exp} &= \cl\{(u,v,w) \in \reals^3 \mid v > 0,\ v\exp(u/v) \leq w\}\\
                &= \{(u,v,w) \in \reals^3 \mid v > 0,\ v\exp(u/v) \leq w\}\\
                &\quad {}\cup \{(u,0,w) \in \reals^3 \mid u \leq 0,\ w \geq 0\},
            \end{aligned}
        \end{equation*}
        where $\cl C$ denotes the closure of the set $C$.
    \item The 3-dimensional power cone with a fixed parameter $0 < \alpha < 1$,
        \begin{equation*}
            \cK_{\mathrm{pow}}^{\alpha} = \{(u,v,w) \in \reals^3 \mid u \geq 0,\ v \geq 0,\ |w| \leq u^{\alpha}v^{1-\alpha}\}.
        \end{equation*}
\end{itemize}
Constraints involving these cones can be combined into a finite Cartesian product to obtain the cone $\cK$ in the target formulations (\ref{prob:conic}) and (\ref{prob:qconic}).

\subsubsection{Examples}\label{sec:target_prob_eg}
Here we illustrate the use of the target formulation commands with some simple examples.
First, consider the epigraph problem (\ref{prob:min_exp_epi}), which is declared above as \code{minExpEpi a}.
Its objective is affine, and its constraints admit conic representations.
We can therefore obtain a conic formulation with a single terminal command:
\begin{lstlisting}[language=zhlean]
reformulation minExpConic : (minExpEpi a) := by
  conic
\end{lstlisting}
The command \code{conic} rewrites the lower bound $a \leq x$ as $x-a \in \reals_+$ and the exponential bound $\exp x \leq t$ as $(x,1,t) \in \cK_{\exp}$, yielding
\begin{equation*}
    \begin{array}{ll}
        \mbox{minimize} & t\\
        \mbox{subject to} & x-a \in \reals_+\\
                          & (x,1,t) \in \cK_{\exp}.
    \end{array}
\end{equation*}
The certificate \code{minExpConic.equiv a} relates this formulation to \code{minExpEpi a}.
The additional certificate \code{minExpConic.isConic a} establishes its conic structure:
\begin{lstlisting}[language=zhlean]
example : IsConic (minExpConic a) := minExpConic.isConic a
\end{lstlisting}
Printing the final conic problem with \code{\#printp minExpConic} yields:
\begin{lstlisting}[language=zhlean,style=zhoutput]
problem (x t : ℝ)
  let cost := Real.exp x
  minimize t
  subject to
    lower : x - a ∈ ℝ₊
    epiBound_conic_1 : (x, 1, t) ∈ EXP
\end{lstlisting}
Here, \code{EXP} denotes the exponential cone $\cK_{\exp}$.

To illustrate an intermediate command, consider the problem (\ref{prob:min_exp_plus_quad}) with objective $\exp x + \lambda x^2$ and $\lambda \geq 0$.
We may introduce a bound on the exponential term while retaining the quadratic term in the objective:
\begin{lstlisting}[language=zhlean]
reformulation expPlusSqQuadConic : (expPlusSq lam) := by
  epigraph t at (Real.exp x) as epiExp
  conic at epiExp
  qconic
\end{lstlisting}
Here, \code{conic at epiExp} rewrites only the named exponential bound and allows the script to continue.
The terminal command \code{qconic} then certifies the complete quadratic conic formulation
\begin{equation*}
    \begin{array}{ll}
        \mbox{minimize} & t + \lambda x^2\\
        \mbox{subject to} & (x,1,t) \in \cK_{\exp},
    \end{array}
\end{equation*}
with variables $x,t \in \reals$.
As in the earlier example, \morew{} uses the hypothesis \code{hlam} from the surrounding context, which establishes here the required convexity of the retained quadratic objective.
Printing this problem with \code{\#printp expPlusSqQuadConic} yields:
\begin{lstlisting}[language=zhlean,style=zhoutput]
problem (x t : ℝ)
  minimize t + lam * x ^ 2
  subject to
    epiExp_conic_1 : (x, 1, t) ∈ EXP
\end{lstlisting}

Finally, consider the problem
\begin{equation*}
    \begin{array}{ll}
        \mbox{minimize} & t\\
        \mbox{subject to} & |x^2-1| \leq t,
    \end{array}
\end{equation*}
with variables $x,t \in \reals$.
Although the absolute value is nonsmooth, its bound can be replaced by two smooth inequalities.
The following code declares this problem and applies the corresponding rewrite:
\begin{lstlisting}[language=zhlean]
def absQuadBound :=
  problem (x t : ℝ)
    minimize t
    subject to bound : |x ^ 2 - 1| ≤ t

reformulation absQuadBoundNLP : absQuadBound := by
  nlp at bound
  nlp
\end{lstlisting}
The intermediate command \code{nlp at bound} replaces the absolute value bound by the equivalent inequalities
\begin{equation*}
    x^2-1 \leq t\quad\mbox{and}\quad -(x^2-1) \leq t.
\end{equation*}
The final \code{nlp} command certifies that the objective and the constraint residuals $x^2-1-t$ and $1-x^2-t$ are twice continuously differentiable on $\reals^2$.
The generated certificate \code{absQuadBoundNLP.\allowbreak{}isSmoothNLP} records this structure.
Calling \code{\#printp absQuadBoundNLP} returns:
\begin{lstlisting}[language=zhlean,style=zhoutput]
problem (x t : ℝ)
  minimize t
  subject to
    bound_nlp_1 : x ^ 2 - 1 ≤ t
    bound_nlp_2 : -(x ^ 2 - 1) ≤ t
\end{lstlisting}

We should note that in the last two examples, the intermediate command is in fact optional, since the corresponding terminal command can also apply the supported constraint rewrite automatically.
We include the intermediate command here only for illustrative purposes.

\subsection{Constraint representations}\label{sec:constr_rep}
\morew{} uses certified constraint representations to rewrite supported constraints into forms compliant with a target problem formulation.
Each representation establishes an equivalence between a source constraint and replacement constraints, possibly introducing auxiliary variables.
Specifically, let $C$ be a source predicate of the variable $x$, which may express, \eg, cone membership, matrix definiteness, or a conjunction of constraints.
A representation theorem establishes
\begin{equation}\label{eq:constraint_repr}
    C(x)\quad\iff\quad \exists u,\ \tilde{C}(x,u),
\end{equation}
where $u$ denotes the auxiliary variables and $\tilde{C}(x,u)$ describes the replacement constraints.
The equivalence holds for every $x$ in the domain of the representation.
Thus, the original constraint holds exactly when the auxiliary variables can be chosen to satisfy the replacement constraints.

In \morew{}, the structure \code{ConstraintRepr C} implements the general representation (\ref{eq:constraint_repr}) by storing the type of auxiliary variables, the target predicate $\tilde{C}$, and a proof of the equivalence.
For convenience, \morew{} also provides specialized structures for epigraph, hypograph, and graph constraints, as shown below.
Each can be converted to a \code{ConstraintRepr} for its source predicate.
\begin{center}
\begin{tabular}{@{}ll@{}}
    \textbf{Representation} & \textbf{Certified equivalence}\\
    \hline
    \code{EpigraphRepr f} & $f(x) \leq t \iff \exists u,\ \tilde{C}(x,t,u)$\\
    \code{HypographRepr f} & $f(x) \geq t \iff \exists u,\ \tilde{C}(x,t,u)$\\
    \code{GraphRepr f} & $f(x) = y \iff \exists u,\ \tilde{C}(x,y,u)$
\end{tabular}
\end{center}
Obviously, the auxiliary type and target predicate $\tilde{C}$ are specific to each representation.
The equivalences hold for every admissible input $x$ and every epigraph/hypograph bound $t$ or graph coordinate $y$.

\morew{} provides built-in constraint representations of the form described above, so that the \code{conic}, \code{qconic}, and \code{nlp} commands can select and apply automatically, as in the examples presented in \S\ref{sec:target_prob_eg}.
These representations are registered using the Lean attributes \code{@[morew\_conic]} and \code{@[morew\_nlp]}, which populate two extensible registries.
The \code{conic} and \code{qconic} commands share the first registry, while \code{nlp} uses the second.
Users can extend either registry with additional certified representations, and the same representation may be registered in both.
We illustrate this idea in the following several paragraphs.

\paragraph{Custom representation.}
Consider the absolute deviation of $x \in \reals$ from a fixed center $c \in \reals$, given by $f(x) = |x - c|$.
Its epigraph constraint $f(x) \leq t$ satisfies
\begin{equation}\label{eq:abs_deviation_epi}
    |x - c| \leq t\quad\iff\quad x - c\leq t\ \wedge\ -(x - c)\leq t,
\end{equation}
which can be packaged in \morew{} as an \code{EpigraphRepr} certificate:
\begin{lstlisting}[language=zhlean]
def absDeviation (c x : ℝ) : ℝ := |x - c|

@[morew_conic, morew_nlp]
def absDeviationEpi (c : ℝ) :
    EpigraphRepr (absDeviation c) where
  Auxiliary := Unit
  target x t _ := x - c ≤ t ∧ -(x - c) ≤ t
  source_iff_exists x t := Rewrite.absEpigraph.source_iff_exists (x - c) t
\end{lstlisting}
Here, \code{absDeviation c} fixes the center $c$, and \code{absDeviationEpi c} provides an epigraph representation of this function.
The type \code{Unit} contains a single value, so \code{Auxiliary := Unit} introduces no additional optimization coordinates; the placeholder \code{\_} ignores this auxiliary argument.
The \code{target} field specifies the two affine inequalities in (\ref{eq:abs_deviation_epi}).
The proof field recorded in \code{source\_iff\_exists} reuses the \morew{}-provided representation of absolute values, defined as \code{Rewrite.\allowbreak{}absEpigraph}, at $x-c$ to establish the equivalence.

\paragraph{Use in reformulations.}
The following example uses \code{absDeviationEpi} to apply the equivalence in (\ref{eq:abs_deviation_epi}) within a problem reformulation:
\begin{lstlisting}[language=zhlean]
def absDeviationMin (c : ℝ) :=
  problem (x t : ℝ)
    minimize t
    subject to deviation : absDeviation c x ≤ t

variable (c : ℝ)

reformulation absDeviationMinConic : (absDeviationMin c) := by
  conic at deviation using absDeviationEpi
  conic
\end{lstlisting}
Here, the \code{using absDeviationEpi} clause instructs the first \code{conic} command to apply the custom representation to the absolute deviation constraint.
Note that since the two attributes \code{@[morew\_conic, morew\_nlp]} above already register this representation for automatic selection by \code{conic}, \code{qconic}, and \code{nlp}, the final \code{conic} command alone in fact suffices to perform the entire reformulation.
Finally, calling \code{\#printp absDeviationMinConic} yields:
\begin{lstlisting}[language=zhlean,style=zhoutput]
problem (x t : ℝ)
  minimize t
  subject to
    deviation_conic_1 : t - (x - c) ∈ ℝ₊
    deviation_conic_2 : t + (x - c) ∈ ℝ₊
\end{lstlisting}

\paragraph{Use in proofs.}
These constraint representations could also be invoked directly as a theorem.
For example, consider the \code{absDeviationEpi} representation above, we have
\begin{lstlisting}[language=zhlean]
example (c x t : ℝ) :
    absDeviation c x ≤ t ↔ x - c ≤ t ∧ -(x - c) ≤ t := by
  simpa only [absDeviationEpi, exists_const] using
    (absDeviationEpi c).source_iff_exists x t
\end{lstlisting}
Here, simplification unfolds the representation and removes the existential quantifier over \code{Unit}, since the target predicate ignores its auxiliary argument.
The same approach applies to the general \code{ConstraintRepr C} representation through its \code{source\_iff\_exists} field.
We will see more examples of these ideas later in \S\ref{sec:rew_verif}.

\section{Examples and applications}\label{sec:applications}
In this section we illustrate how \morew{} supports different aspects of optimization reformulation.
We consider three typical application scenarios: the construction of conic formulations from nonlinear programs (\S\ref{sec:conic_reformulations}), the exploration between alternative reduction paths (\S\ref{sec:paths}), and the verification of reusable rewrite rules (\S\ref{sec:rew_verif}).
The Lean scripts associated with these examples are fully open-source and available at
\begin{quote}
    \url{https://github.com/dxogrp/morew-examples}.
\end{quote}

\subsection{Conic reformulations}\label{sec:conic_reformulations}
We first demonstrate the use of \morew{} combining multiple reformulation steps, \eg, change of variables, auxiliary bounds, and constraint rewrites, via the commands listed in \S\ref{sec:reform_command} to derive conic formulations of some nonlinear programs.

\subsubsection{Robust multiplicative calibration}
Suppose positive measurements $q \in \reals_{++}^m$ approximately satisfy a multiplicative model
\begin{equation*}
    q_i \approx x^{a_i} y^{b_i},\quad i = 1, \ldots, m,
\end{equation*}
where $a, b \in \reals^m$ are fixed and $x, y \in \reals_{++}$ are unknown.
Let $c_i = \log q_i$ for $i = 1, \ldots, m$, then we have the logarithmic residual $r \in \reals^m$ given by
\begin{equation*}
    r_i = a_i \log x + b_i \log y - c_i,\quad i = 1, \ldots, m.
\end{equation*}
Suppose we want to find a robust calibration of the unknowns $x$ and $y$ by minimizing the residual vector $r$ with respect to the (componentwise) Huber penalty $h_M \colon \reals \to \reals$, \ie,
\begin{equation}\label{eq:huber}
    h_M(r_i) = \left\{\begin{array}{ll}
        r_i^2, & |r_i| \leq M\\
        2 M|r_i| - M^2, & |r_i| > M
    \end{array}\right.
\end{equation}
with parameter $M > 0$ for $i = 1, \ldots, m$.
The associated optimization problem is then
\begin{equation}\label{prob:robust_calibration}
    \begin{array}{ll}
        \mbox{minimize} & \sum_{i=1}^m h_M(a_i \log x + b_i \log y - c_i)\\
        \mbox{subject to} & x > 0,\quad y > 0,
    \end{array}
\end{equation}
where $x, y \in \reals$ are the optimization variables.
We could use the following code snippet to declare this problem in \morew{}:
\begin{lstlisting}[language=zhlean]
def calibration (a b c : Fin m → ℝ) (M : ℝ) :=
  problem (x y : ℝ)
    minimize ∑ i, Fn.huber M (a i * Real.log x + b i * Real.log y - c i)
    subject to
      pos_x : 0 < x
      pos_y : 0 < y
\end{lstlisting}
Here, \code{Fn.huber M} is a built-in function in \morew{} that implements the Huber penalty (\ref{eq:huber}) with parameter $M$.

In this paragraph we first derive an equivalent conic formulation of problem (\ref{prob:robust_calibration}) by hand.
We will see in the next paragraph how \morew{} can automate this procedure.
Note that in the following derivations we only require $M \geq 0$; when $M = 0$, the Huber penalty is identically zero so the objective is constant and the problem is trivial.
First we perform change of variables by substituting $x = \exp u$ and $y = \exp v$.
This is justified since $x$ and $y$ are constrained to be positive, \ie, for all feasible $(x,y)$, we have $(u,v) = (\log x, \log y)$, so the substitutions cover all feasible points.
As a result, the residual vector $r \in \reals^m$ becomes
\begin{equation*}
    r = a u + b v - c,
\end{equation*}
which is affine in the new variables $u, v \in \reals$.
Next we introduce a scalar epigraph variable $t \in \reals$ to bound the sum of Huber penalties over the residual components, and then rewrite this sum using its conic representation.
This yields a conic formulation of the original problem (\ref{prob:robust_calibration}), given by
\begin{equation}\label{prob:robust_calibration_conic}
    \begin{array}{ll}
        \mbox{minimize} & t\\
        \mbox{subject to} & (t - 2 M \ones^T s,\ 1/2,\ z) \in \cK_{\mathrm{rsoc}}^m\\
                          & -s \preceq a u + b v - c - z \preceq s,
    \end{array}
\end{equation}
where $u, v, t \in \reals$ and $s, z \in \reals^m$ are the optimization variables.
In particular, the vectors $s, z$ are auxiliary variables introduced by the conic representation of the sum of Huber penalties.
To see the equivalence, note first that the rotated second-order cone constraint is equivalent to
\begin{equation*}
    \norm{z}_2^2 + 2M\ones^T s \leq t,
\end{equation*}
while the vector inequalities require $|r_i-z_i| \leq s_i$ for each component and hence imply $s \succeq 0$.
For $M \geq 0$, the Huber penalty satisfies the scalar identity
\begin{equation*}
    h_M(r_i) = \inf_{\zeta \in \reals}\left(\zeta^2 + 2M|r_i-\zeta|\right).
\end{equation*}
Minimizing the quadratic expressions on the regions $\zeta \leq r_i$ and $\zeta \geq r_i$ gives the minimizer $\zeta = \min\{M,\max\{-M,r_i\}\}$, whose objective value agrees with the piecewise definition (\ref{eq:huber}).
Thus every feasible point of the conic problem (\ref{prob:robust_calibration_conic}) satisfies
\begin{equation*}
    \sum_{i=1}^m h_M(r_i)
    \leq \sum_{i=1}^m \left(z_i^2 + 2M|r_i-z_i|\right)
    \leq \norm{z}_2^2 + 2M\ones^T s
    \leq t.
\end{equation*}
Conversely, whenever $\sum_{i=1}^m h_M(r_i) \leq t$, choose $z_i = \min\{M,\max\{-M,r_i\}\}$ and $s_i = |r_i-z_i|$ for each component.
These choices satisfy the vector inequalities in (\ref{prob:robust_calibration_conic}) and give $\norm{z}_2^2 + 2M\ones^T s = \sum_{i=1}^m h_M(r_i) \leq t$, so the conic constraint with respect to $\cK_{\mathrm{rsoc}}^m$ also holds.
The auxiliary variables $s, z$ therefore exist exactly when the epigraph inequality $\sum_{i=1}^m h_M(r_i) \leq t$ holds.
Together with the exponential change of variables, this establishes equivalence of the conic formulation (\ref{prob:robust_calibration_conic}) to the original problem (\ref{prob:robust_calibration}).

The rewrite procedure above is a typical example of a reformulation that combines multiple steps, which can be time-consuming and error-prone to perform by hand.
In \morew{}, however, these transformations can be easily specified by the following script.
\begin{lstlisting}[language=zhlean]
variable (a b c : Fin m → ℝ) (M : ℝ) (hM : 0 ≤ M)

reformulation calibrationConic :
    (calibration a b c M) := by
  substitute x := Real.exp u
  substitute y := Real.exp v
  epigraph t as loss
  conic
\end{lstlisting}
Here, \code{calibration} and \code{calibrationConic} correspond to the mathematical formulations (\ref{prob:robust_calibration}) and (\ref{prob:robust_calibration_conic}), respectively.
The final \code{conic} command applies the built-in representation of the Huber sum, using \code{hM} to establish the required condition $M \geq 0$.
\morew{} reuses its equivalence proof and composes it with the certificates for the preceding substitutions and epigraph step.
The following examples check the equivalence of these two formulations and the conic structure of the latter:
\begin{lstlisting}[language=zhlean]
example : GlobalEquiv (calibration a b c M)
    (calibrationConic a b c M) :=
  calibrationConic.equiv a b c M hM

example : IsConic (calibrationConic a b c M) :=
  calibrationConic.isConic a b c M
\end{lstlisting}

\subsubsection{Maximum-determinant matrix completion}
Consider a symmetric $3 \times 3$ matrix with unit diagonal and two prescribed off-diagonal entries $a, b \in \reals$.
We choose the remaining entry by maximizing the log-determinant:
\begin{equation}\label{prob:matrix_completion}
    \begin{array}{ll}
        \mbox{maximize} & \log \det X\\
        \mbox{subject to} & X \succ 0,\quad \diag(X) = \ones\\
                          & X_{12} = a,\quad X_{23} = b,
    \end{array}
\end{equation}
where $X \in \symms^3$ is the optimization variable, and $\diag(X)$ denotes the vector of diagonal entries of $X$.
Since the logarithm is strictly increasing on positive arguments, this also maximizes the determinant among feasible completions.
The corresponding declaration in \morew{} is
\begin{lstlisting}[language=zhlean]
def maxDet (a b : ℝ) :=
  problem (X : SymmMatrix 3)
    maximize Fn.logDet X.toMatrix
    subject to
      dom : X.toMatrix.PosDef
      diag : (fun i => X.toMatrix i i) = (fun _ : Fin 3 => (1 : ℝ))
      obs1 : X.toMatrix 0 1 = a
      obs2 : X.toMatrix 1 2 = b
\end{lstlisting}
Here, \code{SymmMatrix 3} bundles a real $3 \times 3$ matrix with a proof of symmetry.
The accessor \code{toMatrix} returns the underlying matrix, on which the objective and constraints are expressed.

To derive a conic formulation, introduce a hypograph variable $t \in \reals$ with $t \leq \log \det X$.
The log-determinant bound admits a representation using a lower triangular matrix $Z \in \reals^{3 \times 3}$ and a vector $u \in \reals^3$.
Writing $D = \diag (Z_{11}, Z_{22}, Z_{33})$, we obtain the following equivalent formulation:
\begin{equation}\label{prob:matrix_completion_conic}
    \begin{array}{ll}
        \mbox{maximize} & t\\
        \mbox{subject to} & X \succ 0,\quad \diag(X) = \ones\\
                          & X_{12} = a,\quad X_{23} = b\\
                          & \left[\begin{array}{cc} X & Z \\ Z^T & D \end{array}\right] \succeq 0\\
                          & (u_i, 1, Z_{ii}) \in \cK_{\exp},\quad i = 1, 2, 3\\
                          & t \leq \ones^T u,
    \end{array}
\end{equation}
where the optimization variables are $X \in \symms^3$, $t \in \reals$, $u \in \reals^3$, and a lower triangular matrix $Z \in \reals^{3 \times 3}$; $D$ is determined by $Z$ as defined above.
To verify the equivalence between (\ref{prob:matrix_completion}) and (\ref{prob:matrix_completion_conic}), the exponential cone constraints first give $Z_{ii} \geq \exp u_i > 0$.
Thus $D \succ 0$ and the lower triangular matrix $Z$ is invertible.
By the Schur complement, the block constraint implies
\begin{equation}\label{eq:logdet_schur_comp}
    X \succeq Z D^{-1} Z^T \succ 0.
\end{equation}
The explicit constraint $X \succ 0$ in (\ref{prob:matrix_completion_conic}) is therefore redundant.
We show below how to certify its removal in \morew{}.
Since $\det Z = \det D = \prod_{i = 1}^3 Z_{ii}$, multiplicativity of the determinant gives
\begin{equation*}
    \det (Z D^{-1} Z^T) = \frac{(\det Z)^2}{\det D} = \prod_{i = 1}^3 Z_{ii}.
\end{equation*}
Monotonicity of the log-determinant on positive definite matrices therefore gives
\begin{equation*}
    \begin{aligned}
        t &\leq \ones^T u \leq \sum_{i = 1}^3 \log Z_{ii}\\
          &= \log \det (Z D^{-1} Z^T) \leq \log \det X.
    \end{aligned}
\end{equation*}
Conversely, for $X \succ 0$, take a factorization $X = L D L^T$, where $L$ is lower triangular with unit diagonal and $D$ is diagonal with positive entries.
Choose $Z = L D$ and $u_i = \log D_{ii}$.
Then $Z$ is lower triangular and $Z_{ii} = D_{ii}$, consistent with the definition of $D$.
The exponential cone constraints hold with equality, and
\begin{equation*}
    \left[\begin{array}{cc} X & Z \\ Z^T & D \end{array}\right]
    = \left[\begin{array}{c} L \\ I \end{array}\right] D
      \left[\begin{array}{cc} L^T & I \end{array}\right] \succeq 0,
\end{equation*}
where $I$ is the $3 \times 3$ identity matrix.
Moreover, $\ones^T u = \log \det X$, so any $t \leq \log \det X$ satisfies the remaining constraint.
The two directions together hence establish that the auxiliary constraints in (\ref{prob:matrix_completion_conic}) represent $X \succ 0$ and $t \leq \log \det X$ exactly, establishing equivalence of (\ref{prob:matrix_completion}) and (\ref{prob:matrix_completion_conic}).

In \morew{}, a direct reformulation introduces the hypograph bound to the log-determinant objective and then applies \code{conic}:
\begin{lstlisting}[language=zhlean]
variable (a b : ℝ)

reformulation maxDetConic : (maxDet a b) := by
  hypograph t as logDet_bound
  conic
\end{lstlisting}
This command rewrites both the log-determinant bound and the explicit domain constraint $X \succ 0$.
The latter introduces an additional symmetric matrix $W \in \symms^3$ and the constraint
\begin{equation*}
    \left[\begin{array}{cc} X & I \\ I & W \end{array}\right] \succeq 0.
\end{equation*}
To avoid this redundant block, we first rewrite only \code{logDet\_bound} and then remove \code{dom} using the Schur complement inequality (\ref{eq:logdet_schur_comp}).
\begin{lstlisting}[language=zhlean]
reformulation maxDetReduced : (maxDet a b) := by
  hypograph t as logDet_bound
  conic at logDet_bound
  remove at dom using (by
    intro point retained
    exact ((Morew.Conic.LogDet.hypograph_iff
      point.1.1.toMatrix point.1.2 (by decide)).mpr
      ⟨point.2.1, point.2.2, retained.2.2.2⟩).1)
  conic
\end{lstlisting}
Here, \code{hypograph\_iff} is the verified equivalence underlying the log-determinant conic representation.
Its reverse implication supplies the positive definiteness condition from the retained constraints, justifying \code{remove}.
The final \code{conic} command therefore certifies (\ref{prob:matrix_completion_conic}) with the explicit constraint $X \succ 0$ removed.
Similar checks as in the previous example verify the equivalence of the two formulations \code{maxDet} and \code{maxDetReduced}, and the conic structure of the latter.

\subsection{Alternative reduction paths}\label{sec:paths}
Now we illustrate how \morew{} can explore alternative reformulation paths to derive different equivalent formulations of the same problem.
This is particularly useful when, \eg, the user wants to compare different reformulations for numerical performance or to compare between different solvers that support different problem classes.
We consider two typical problems appearing in machine learning as examples to illustrate these ideas.

\subsubsection{Lasso regression}
The problem of lasso regression~\cite{santosa1986linear,tibshirani1996regression} aims to find a sparse linear model that fits a given dataset.
Specifically, let $A \in \reals^{m \times n}$ and $b \in \reals^m$ be given data, and let $\lambda \geq 0$ be a fixed parameter.
The lasso regression problem is then
\begin{equation}\label{prob:lasso}
    \begin{array}{ll}
        \mbox{minimize} & \norm{A x - b}_2^2 + \lambda \norm{x}_1,
    \end{array}
\end{equation}
where $x \in \reals^n$ is the optimization variable.
The corresponding declaration in \morew{} is
\begin{lstlisting}[language=zhlean]
open Matrix

def lasso (A : Matrix (Fin m) (Fin n) ℝ) (b : Fin m → ℝ)
    (lam : ℝ) :=
  problem (x : Fin n → ℝ)
    minimize Fn.norm2 (A *ᵥ x - b) ^ 2 + lam * Fn.norm1 x
\end{lstlisting}
Here, \code{Fn.norm2} and \code{Fn.norm1} denote the $\ell_2$- and the $\ell_1$-norm, respectively.

We consider rewriting (\ref{prob:lasso}) into a conic form (\ref{prob:conic}) and a quadratic conic form (\ref{prob:qconic}).
Both reduction paths introduce an epigraph bound $s \in \reals$ on the nonsmooth regularizer $\norm{x}_1$.
Representing this bound with an auxiliary vector $z \in \reals^n$ gives the quadratic conic formulation
\begin{equation}\label{prob:lasso_qconic}
    \begin{array}{ll}
        \mbox{minimize} & \norm{A x - b}_2^2 + \lambda s\\
        \mbox{subject to} & x \preceq z,\quad -x \preceq z\\
                          & \ones^T z \leq s,
    \end{array}
\end{equation}
where $x, z \in \reals^n$ and $s \in \reals$ are the optimization variables.
Expanding the least squares loss makes the objective's quadratic structure explicit:
\begin{equation*}
    \norm{A x - b}_2^2 + \lambda s
    = \frac{1}{2} x^T (2 A^T A) x + {(-2 A^T b)}^T x + \lambda s + b^T b.
\end{equation*}
For the combined variable $y = {\left[\begin{array}{ccc}
    x^T & s & z^T
\end{array}\right]}^T \in \reals^{2n+1}$, define the coefficients
\begin{equation*}
    P = \left[\begin{array}{ccc}
        2 A^T A & 0 & 0\\
        0 & 0 & 0\\
        0 & 0 & 0
    \end{array}\right],\qquad
    q = \left[\begin{array}{c}
        -2 A^T b\\
        \lambda\\
        0
    \end{array}\right],\qquad
    r = b^T b.
\end{equation*}
Then we have $P \succeq 0$, and the objective of (\ref{prob:lasso_qconic}) equals $(1/2) y^T P y + q^T y + r$.
Since the affine inequalities of the problem (\ref{prob:lasso_qconic}) can be represented using nonnegative cones, it indeed has the quadratic conic form (\ref{prob:qconic}).
Alternatively, we can introduce an additional bound $t \in \reals$ on the least squares loss and represent it using the rotated second-order cone.
This yields the problem
\begin{equation}\label{prob:lasso_conic}
    \begin{array}{ll}
        \mbox{minimize} & t + \lambda s\\
        \mbox{subject to} & x \preceq z,\quad -x \preceq z\\
                          & \ones^T z \leq s\\
                          & (t,\ 1/2,\ A x - b) \in \cK_{\mathrm{rsoc}}^m,
    \end{array}
\end{equation}
where the optimization variables are $x, z \in \reals^n$ and $s, t \in \reals$.
This formulation has an affine objective and conic constraints with respect to the Cartesian product of nonnegative and rotated second-order cones, so it is a conic program of the form (\ref{prob:conic}).
With some basic convex analysis techniques (\eg, \cite[part I]{boyd2004convex}), we can easily verify that the two reformulations (\ref{prob:lasso_qconic}) and (\ref{prob:lasso_conic}) are equivalent to the original problem (\ref{prob:lasso}).

In \morew{}, these two choices are specified by the following scripts:
\begin{lstlisting}[language=zhlean]
variable (A : Matrix (Fin m) (Fin n) ℝ) (b : Fin m → ℝ)
  (lam : ℝ) (hlam : 0 ≤ lam)

reformulation lassoQuadConic : (lasso A b lam) := by
  epigraph s at (Fn.norm1 x) as regularizer
  qconic

reformulation lassoConic : (lasso A b lam) := by
  epigraph s at (Fn.norm1 x) as regularizer
  epigraph t at (Fn.norm2 (A *ᵥ x - b) ^ 2) as loss
  conic
\end{lstlisting}
The declarations \code{lassoQuadConic} and \code{lassoConic} correspond to (\ref{prob:lasso_qconic}) and (\ref{prob:lasso_conic}), respectively.
In both cases, \morew{} introduces auxiliary variables through the built-in epigraph representation associated with the $\ell_1$-norm bound (\cf, \S\ref{sec:constr_rep}).
The \code{qconic} command recognizes and certifies the quadratic structure directly from the norm expression, so the expansion need not be specified in the script.
The additional epigraph step in the second script allows \code{conic} to replace the least squares loss bound by a rotated second-order cone constraint.
Equivalence and problem structure certificates for the reformulations \code{lassoQuadConic} and \code{lassoConic} are provided by \morew{} as follows, where both equivalence certificates use \code{hlam} to justify replacing the regularizer by an upper bound in the objective.
\begin{lstlisting}[language=zhlean]
example : GlobalEquiv (lasso A b lam)
    (lassoQuadConic A b lam) :=
  lassoQuadConic.equiv A b lam hlam

example : IsQuadConic (lassoQuadConic A b lam) :=
  lassoQuadConic.isQuadConic A b lam

example : GlobalEquiv (lasso A b lam)
    (lassoConic A b lam) :=
  lassoConic.equiv A b lam hlam

example : IsConic (lassoConic A b lam) :=
  lassoConic.isConic A b lam
\end{lstlisting}

\subsubsection{Constrained ridge regression}
As a second example, we consider the problem of ridge regression~\cite{phillips1962technique,hoerl1970ridge,tikhonov1977solutions} with a linear equality constraint, given by
\begin{equation}\label{prob:ridge}
    \begin{array}{ll}
        \mbox{minimize} & \norm{Ax - b}_2^2 + \lambda \norm{x}_2^2\\
        \mbox{subject to} & Cx = d,
    \end{array}
\end{equation}
where $x \in \reals^n$ is the optimization variable, $A \in \reals^{m \times n}$ and $C \in \reals^{k \times n}$ are given matrices, $b \in \reals^m$ and $d \in \reals^k$ are given vectors, and $\lambda \geq 0$ is a fixed parameter.
The corresponding \morew{} declaration names the two terms, \ie, least squares loss and Tikhonov penalty, so that later steps can select either expression.
\begin{lstlisting}[language=zhlean]
def ridge (A : Matrix (Fin m) (Fin n) ℝ) (b : Fin m → ℝ)
    (C : Matrix (Fin k) (Fin n) ℝ) (d : Fin k → ℝ) (lam : ℝ) :=
  problem (x : Fin n → ℝ)
    let loss := Fn.norm2 (A *ᵥ x - b) ^ 2
    let penalty := Fn.norm2 x ^ 2
    minimize loss + lam * penalty
    subject to balance : C *ᵥ x = d
\end{lstlisting}

The problem (\ref{prob:ridge}) admits all three target formulations supported by \morew{}.
First, its objective is a quadratic polynomial and its equality constraint is affine, so it already defines a smooth nonlinear program of the form (\ref{prob:nlp}) on $\reals^n$.
Second, the quadratic conic formulation preserves the original objective and variable $x$.
Expanding the objective gives $(1/2)x^T P x + q^T x + r$, where
\begin{equation*}
    P = 2(A^T A + \lambda I),\qquad q = -2A^T b,\qquad r = b^T b.
\end{equation*}
Here, $I$ is the $n \times n$ identity matrix, and $\lambda \geq 0$ implies $P \succeq 0$.
The linear equality constraint can be represented using the zero cone, so the problem (\ref{prob:ridge}) also naturally has the quadratic conic form (\ref{prob:qconic}).
Finally, introducing epigraph variables $t, s \in \reals$ on the loss and penalty terms respectively gives the conic formulation
\begin{equation}\label{prob:ridge_conic}
    \begin{array}{ll}
        \mbox{minimize} & t + \lambda s\\
        \mbox{subject to} & (t,\ 1/2,\ Ax-b) \in \cK_{\mathrm{rsoc}}^m\\
                          & (s,\ 1/2,\ x) \in \cK_{\mathrm{rsoc}}^n\\
                          & Cx = d,
    \end{array}
\end{equation}
where $x \in \reals^n$ and $t,s \in \reals$ are the optimization variables.
The two rotated second-order cone constraints express $\norm{Ax-b}_2^2 \leq t$ and $\norm{x}_2^2 \leq s$, respectively.

These three paths are specified in \morew{} as follows:
\begin{lstlisting}[language=zhlean]
variable (A : Matrix (Fin m) (Fin n) ℝ) (b : Fin m → ℝ)
  (C : Matrix (Fin k) (Fin n) ℝ) (d : Fin k → ℝ) (lam : ℝ)

reformulation ridgeNLP : (ridge A b C d lam) := by
  nlp

variable (hlam : 0 ≤ lam)

reformulation ridgeQuadConic : (ridge A b C d lam) := by
  qconic

reformulation ridgeConic : (ridge A b C d lam) := by
  epigraph t at loss as lossBound
  epigraph s at penalty as penaltyBound
  conic
\end{lstlisting}
The \code{nlp} and \code{qconic} commands certify the smooth and quadratic structure directly from the squared norm expressions, without introducing auxiliary variables.
The two epigraph steps in \code{ridgeConic} introduce the bounds used in (\ref{prob:ridge_conic}), while \code{conic} finalizes and certifies the conic structure of the resulting formulation.
Note that the hypothesis \code{hlam}, asserting $\lambda \geq 0$, serves different purposes in the last two paths:
It certifies convexity of the objective for \code{qconic} and ensures that replacing the penalty by an upper bound preserves equivalence for \code{conic}.
The \code{nlp} path, however, requires no sign assumption for this parameter, since the objective is smooth for every $\lambda \in \reals$.

\subsection{Rewrite verification}\label{sec:rew_verif}
This section illustrates how existing mathematical identities for problem reduction can be stated and checked in \morew{}, and how the resulting formalized theorems or certificates can be packaged for repeated use in a rewriting script.
In practice, these ideas can for instance help developers of, \eg, symbolic optimization modeling frameworks and numerical solvers, to verify the mathematical identities underlying their rewrite rules embedded in the system.

\subsubsection{Standard transformations}
The following paragraphs cover examples for epigraph, hypograph, and graph representations of common functions.
We first check standard conic modeling identities~\cite{grant2008graph,agrawal2018rewriting,mosekcookbook} using existing equivalence theorems and certified representations in \morew{}.
We then define a graph representation of the square root using smooth polynomial constraints, illustrating an equality reformulation for nonlinear programming.

\paragraph{Absolute value.}
For $x,t \in \reals$,
\begin{equation*}
    |x| \leq t\quad\iff\quad x \leq t\ \wedge\ -x \leq t,
\end{equation*}
which translates the nonsmooth absolute value epigraph bound into two linear inequalities.
\begin{lstlisting}[language=zhlean]
example (x t : ℝ) : |x| ≤ t ↔ x ≤ t ∧ -x ≤ t := by
  simpa only [Rewrite.absEpigraph, exists_const] using
    Rewrite.absEpigraph.source_iff_exists x t
\end{lstlisting}

\paragraph{Euclidean norm.}
For $x \in \reals^n$ and $t \in \reals$,
\begin{equation*}
    \norm{x}_2 \leq t\quad\iff\quad (t,x) \in \cK_{\mathrm{soc}}^n,
\end{equation*}
which translates the Euclidean norm epigraph bound into a second-order cone constraint.
\begin{lstlisting}[language=zhlean]
example {n : Nat} (x : Fin n → ℝ) (t : ℝ) :
    Fn.norm2 x ≤ t ↔ (t, x) ∈ SOC n := by
  simpa only [Conic.SecondOrder.fnNorm2Epigraph,
    Conic.SecondOrder.normEpigraph, exists_const] using
    Conic.SecondOrder.fnNorm2Epigraph.source_iff_exists x t
\end{lstlisting}

\paragraph{Quadratic-over-linear function.}
For $x \in \reals^n$, $t \in \reals$, and $y > 0$,
\begin{equation*}
    \norm{x}_2^2 / y \leq t\quad\iff\quad (t,\ y/2,\ x) \in \cK_{\mathrm{rsoc}}^n,
\end{equation*}
which translates the quadratic-over-linear epigraph bound into a rotated second-order cone constraint.
\begin{lstlisting}[language=zhlean]
example {n : Nat} (x : Fin n → ℝ) (y t : ℝ) (hy : 0 < y) :
    (∑ i, x i ^ 2) / y ≤ t ↔ (t, y / 2, x) ∈ RSOC n :=
  Conic.SecondOrder.sumSquares_div_le_iff x y t hy
\end{lstlisting}

\paragraph{Exponential function.}
For $x,t \in \reals$,
\begin{equation*}
    \exp x \leq t\quad\iff\quad (x,1,t) \in \cK_{\exp},
\end{equation*}
which translates the exponential epigraph bound into an exponential cone constraint.
\begin{lstlisting}[language=zhlean]
example (x t : ℝ) : Real.exp x ≤ t ↔ (x, 1, t) ∈ EXP := by
  simpa only [Conic.Exponential.expEpigraph, exists_const] using
    Conic.Exponential.expEpigraph.source_iff_exists x t
\end{lstlisting}

\paragraph{Log-sum-exp function.}
For $x \in \reals^n$, $t \in \reals$, and $n > 0$,
\begin{equation*}
    \log\left(\sum_{i=1}^n \exp x_i\right) \leq t
    \quad\iff\quad
    \exists u \in \reals^n:\quad
    \left\{\begin{array}{l}
        (x_i - t,\ 1,\ u_i) \in \cK_{\exp},\quad i = 1,\ldots,n,\\
        \sum_{i=1}^n u_i \leq 1,
    \end{array}\right.
\end{equation*}
which translates the log-sum-exp epigraph bound into exponential cone constraints and a linear inequality using the auxiliary vector $u$.
\begin{lstlisting}[language=zhlean]
example {n : Nat} (hn : 0 < n) (x : Fin n → ℝ) (t : ℝ) :
    Fn.logSumExp x ≤ t ↔
      ∃ u : Fin n → ℝ,
        (∀ i, (x i - t, 1, u i) ∈ EXP) ∧ (∑ i, u i) ≤ 1 :=
  (Conic.Exponential.logSumExpEpigraph hn).source_iff_exists x t
\end{lstlisting}

\paragraph{Largest eigenvalue.}
For $A \in \symms^n$, $t \in \reals$, and $n > 0$, with $I$ denoting the $n \times n$ identity matrix,
\begin{equation*}
    \lambda_{\max}(A) \leq t\quad\iff\quad t I - A \succeq 0,
\end{equation*}
which translates the largest eigenvalue epigraph bound into a semidefinite constraint.
\begin{lstlisting}[language=zhlean]
example {n : Nat} (hn : 0 < n)
    (A : {A : Matrix (Fin n) (Fin n) ℝ // A.IsSymm}) (t : ℝ) :
    Fn.lambdaMax A.1 ≤ t ↔
      (t • (1 : Matrix (Fin n) (Fin n) ℝ) - A.1).PosSemidef := by
  simpa only [Conic.Spectral.lambdaMaxEpigraph, exists_const] using
    (Conic.Spectral.lambdaMaxEpigraph hn).source_iff_exists A t
\end{lstlisting}

\paragraph{Logarithm hypograph.}
For $x > 0$ and $t \in \reals$,
\begin{equation*}
    t \leq \log x\quad\iff\quad (t,1,x) \in \cK_{\exp},
\end{equation*}
which translates a hypograph bound on the logarithm into an exponential cone constraint.
\begin{lstlisting}[language=zhlean]
example (x t : ℝ) (hx : 0 < x) :
    t ≤ Real.log x ↔ (t, 1, x) ∈ EXP := by
  simpa only [Conic.Exponential.logHypograph, exists_const] using
    Conic.Exponential.logHypograph.source_iff_exists ⟨x, hx⟩ t
\end{lstlisting}

\paragraph{Square-root graph.}
For $x \geq 0$ and $y \in \reals$,
\begin{equation*}
    y = \sqrt{x}\quad\iff\quad y \geq 0\ \wedge\ y^2 = x,
\end{equation*}
which translates the square root equality into smooth polynomial constraints.
The following custom graph representation packages this identity for use in nonlinear programming reformulations.
\begin{lstlisting}[language=zhlean]
def sqrtGraph :
    GraphRepr (fun x : {x : ℝ // 0 ≤ x} => Real.sqrt x.1) where
  Auxiliary := Unit
  target x y _ := 0 ≤ y ∧ y ^ 2 = x.1
  source_iff_exists x y := by
    simp only [exists_const]
    constructor
    · intro h
      subst y
      exact ⟨Real.sqrt_nonneg _, Real.sq_sqrt x.2⟩
    · rintro ⟨hy, h⟩
      rw [← h, Real.sqrt_sq_eq_abs, abs_of_nonneg hy]

example (x y : ℝ) (hx : 0 ≤ x) :
    y = Real.sqrt x ↔ 0 ≤ y ∧ y ^ 2 = x := by
  simpa only [sqrtGraph, exists_const] using
    sqrtGraph.source_iff_exists ⟨x, hx⟩ y
\end{lstlisting}

Note that although the demonstrated identities can also be proved directly, packaging them as constraint representations, as introduced in \S\ref{sec:constr_rep}, makes their proofs available to the rewriting commands.
The resulting equivalence certificates can then be composed with those of other reformulation steps.

\subsubsection{Schur complement reformulation}\label{sec:schur}
We next use a matrix identity to define and apply a custom rewrite rule.
Let $A \in \symms^m_{++}$ be a fixed positive definite matrix.
For $B \in \reals^{m \times n}$ and $t \in \reals$, the Schur complement gives
\begin{equation}\label{eq:schur}
    tI-B^T A^{-1}B \succeq 0
    \quad\iff\quad
    \left[\begin{array}{cc} A & B \\ B^T & tI \end{array}\right] \succeq 0,
\end{equation}
where $I$ is the $n \times n$ identity matrix.
Since $A$ is fixed, the block matrix on the right is affine in $(B,t)$.
The Schur complement representation (\ref{eq:schur}) therefore replaces a nonlinear matrix inequality by an affine semidefinite constraint while retaining the same optimization variables.

In \morew{}, we package (\ref{eq:schur}) as a custom constraint representation using the constructor \code{ConstraintRepr.ofIff}:
\begin{lstlisting}[language=zhlean]
open Morew.Conic

def schurRepr {m n : Nat} (A : SymmMatrix m)
    (hA : A.toMatrix.PosDef) :
    ConstraintRepr (fun p : Matrix (Fin m) (Fin n) ℝ × ℝ =>
      (Matrix.diagonal (fun _ : Fin n => p.2) -
        p.1.transpose * A.toMatrix⁻¹ * p.1).PosSemidef) :=
  .ofIff (fun p =>
    SymmMatrix.fromBlocks A p.1
      (SymmMatrix.ofMatrix (Matrix.diagonal (fun _ : Fin n => p.2))
        (Matrix.isSymm_diagonal _)) ∈ PSD (m + n)) (by
      intro p
      exact schurComplement_mem_iff A p.1
        (SymmMatrix.ofMatrix (Matrix.diagonal (fun _ : Fin n => p.2))
          (Matrix.isSymm_diagonal _)) hA)
\end{lstlisting}
Here, \code{p.1} and \code{p.2} denote $B$ and $t$, respectively.
The diagonal matrix constructed from \code{p.2} is $tI$, and \code{SymmMatrix.fromBlocks} forms the symmetric block matrix in (\ref{eq:schur}).
Membership in \code{PSD (m + n)} expresses positive semidefiniteness of this block matrix.
The proof applies the existing theorem \code{schurComplement\_mem\_iff} with the positive definiteness hypothesis \code{hA}.
The constructor \code{ofIff} turns this pointwise equivalence into a constraint representation with auxiliary type \code{Unit}, so the rule introduces no additional optimization coordinates.

Noticing that the constraint representation \code{schurRepr} is defined for arbitrary dimensions $m$ and $n$, we can apply it to any problem with a Schur complement constraint of the form (\ref{eq:schur}) for any fixed $A \in \symms_{++}^m$.
As a specific example, consider the problem
\begin{equation}\label{prob:schur}
    \begin{array}{ll}
        \mbox{minimize} & t\\
        \mbox{subject to} & tI-B^T A^{-1}B \succeq 0,
    \end{array}
\end{equation}
where $B \in \reals^{2 \times 2}$ and $t \in \reals$ are the optimization variables, $A \in \symms^2_{++}$ is given data, and $I$ is the $2 \times 2$ identity matrix.
Applying (\ref{eq:schur}) gives an equivalent semidefinite program with the same objective and the constraint
\begin{equation}\label{eq:schur_sdp}
    \left[\begin{array}{cc} A & B \\ B^T & tI \end{array}\right] \in \symms_+^4.
\end{equation}
The source problem and its reformulation are declared in \morew{} as follows:
\begin{lstlisting}[language=zhlean]
def schur (A : SymmMatrix 2) :=
  problem (B : Matrix (Fin 2) (Fin 2) ℝ) (t : ℝ)
    minimize t
    subject to
      schur : (Matrix.diagonal (fun _ : Fin 2 => t) -
        B.transpose * A.toMatrix⁻¹ * B).PosSemidef

variable (A : SymmMatrix 2) (hA : A.toMatrix.PosDef)

reformulation schurConic : (schur A) := by
  conic at schur using schurRepr
  conic
\end{lstlisting}
The first command applies \code{schurRepr} to the named constraint, using the hypothesis \code{hA} from the context.
The final \code{conic} command certifies the affine objective and the resulting $4 \times 4$ semidefinite constraint.
The generated certificates are checked as follows:
\begin{lstlisting}[language=zhlean]
example : GlobalEquiv (schur A) (schurConic A) :=
  schurConic.equiv A hA

example : IsConic (schurConic A) :=
  schurConic.isConic A
\end{lstlisting}
Note that the hypothesis \code{hA} is used here by the equivalence certificate to justify the Schur complement identity, while certifying the conic structure of the reformulation requires no additional assumptions.
Calling \code{\#printp schurConic} yields:
\begin{lstlisting}[language=zhlean,style=zhoutput]
problem (B : Matrix (Fin 2) (Fin 2) ℝ) (t : ℝ)
  minimize t
  subject to
    schur_conic_1 : A.fromBlocks B (Matrix.diagonal fun _ => t) ∈ PSD (2 + 2)
\end{lstlisting}
where \code{schur\_conic\_1} is essentially the semidefinite constraint (\ref{eq:schur_sdp}).

\section{Conclusion and discussion}\label{sec:conclusion}
We introduce \morew{}, a DSL for specifying, rewriting, and certifying mathematical optimization problems in Lean.
User-directed reformulation scripts generate composable equivalence certificates that support the transfer of feasibility and optimality between problems.
Extensible constraint representations make mathematical identities reusable, while structural certificates establish that the resulting problem has conic, quadratic conic, or smooth nonlinear form.
The examples illustrate how these features support the construction of equivalent formulations, the exploration of alternative reduction paths, and the verification of rewrite rules.

Potential applications of \morew{} include documenting and checking optimization derivations in research and teaching, and validating the mathematical rules used in modeling frameworks and solver preprocessing.
In particular, for scenarios where the correctness and reliability of optimization software is critical, \eg, embedded control systems~\cite{schaller2022embedded,zhu2026generation}, \morew{} can help ensure that the underlying mathematical transformations are sound.

The growing use of AI and LLMs in theorem proving and programming also suggests new applications for \morew{}.
AI tools can help generate mathematical formulations and modeling code for optimization~\cite{ahmaditeshnizi2024optimus,astorga2025autoformulation,shi2026automated}, but users still need to understand and verify the results.
In this setting, \morew{} provides a disciplined, shared formal language for users and AI tools to specify optimization problems and their reformulations, together with automatically generated certificates of equivalence.
This could support a development process in which AI tools propose reformulations, users review the assumptions and modeling choices, and Lean checks the resulting proofs.
Recent work has begun to explore AI-assisted formal verification of optimization reformulations~\cite{robbins2026flare,bhattacharyya2026sover,danzinger2026suggestions}.
A disciplined DSL could help make such workflows more systematic and reusable.
We hope that \morew{} will support this combination of AI assistance and formal verification and contribute to more reliable optimization modeling frameworks and solvers for practical applications.

\newpage
\section*{Acknowledgments}
This work has been funded as part of BrainLinks-BrainTools, which is funded by the Federal Ministry of Economics, Science and Arts of Baden-W\"urttemberg within the sustainability program for projects of the Excellence Initiative II, and CRC/TRR 384 ``IN-CODE''.

\newpage
\bibliography{refs}

@book{boyd2004convex,
 author = {S. Boyd and L. Vandenberghe},
 title = {Convex Optimization},
 publisher = {Cambridge University Press},
 year = 2004
}

@article{liberti2009reformulations,
  title = {Reformulations in mathematical programming: {D}efinitions and systematics},
  author = {Liberti, L.},
  journal = {RAIRO---Operations Research},
  volume = {43},
  number = {1},
  pages = {55--85},
  year = {2009},
}

@article{santosa1986linear,
  title={Linear inversion of band-limited reflection seismograms},
  author={Santosa, F. and Symes, W. W.},
  journal={SIAM Journal on Scientific and Statistical Computing},
  volume={7},
  number={4},
  pages={1307--1330},
  year={1986},
  publisher={Society for Industrial and Applied Mathematics}
}

@article{tibshirani1996regression,
  title={Regression shrinkage and selection via the lasso},
  author={Tibshirani, R.},
  journal={Journal of the Royal Statistical Society Series B: Statistical Methodology},
  volume={58},
  number={1},
  pages={267--288},
  year={1996},
  publisher={Oxford University Press}
}

@article{phillips1962technique,
  title={A technique for the numerical solution of certain integral equations of the first kind},
  author={Phillips, D. L.},
  journal={Journal of the ACM},
  volume={9},
  number={1},
  pages={84--97},
  year={1962},
  publisher={Association for Computing Machinery}
}

@article{hoerl1970ridge,
  title={Ridge regression: {B}iased estimation for nonorthogonal problems},
  author={Hoerl, A. E. and Kennard, R. W.},
  journal={Technometrics},
  volume={12},
  number={1},
  pages={55--67},
  year={1970},
  publisher={Taylor \& Francis}
}

@book{tikhonov1977solutions,
  title = {Solutions of Ill-Posed Problems},
  author = {A. N. Tikhonov and V. Y. Arsenin},
  publisher = {John Wiley \& Sons},
  year = {1977},
  note = {Translated from Russian.}
}

@manual{mosekcookbook,
  author = {{MOSEK ApS}},
  title = {{MOSEK Modeling Cookbook}},
  year = {2026},
  note = {Release 3.4.0. Available at \url{https://docs.mosek.com/modeling-cookbook/index.html}.}
}

@article{agrawal2018rewriting,
  title={A rewriting system for convex optimization problems},
  author={Agrawal, A. and Verschueren, R. and Diamond, S. and Boyd, S.},
  journal={Journal of Control and Decision},
  volume={5},
  number={1},
  pages={42--60},
  year={2018},
  publisher={Taylor \& Francis}
}

@article{legat2022mathoptinterface,
  title = {{MathOptInterface}: {A} data structure for mathematical optimization problems},
  author = {Legat, B. and Dowson, O. and {Dias Garcia}, J. and Lubin, M.},
  journal = {INFORMS Journal on Computing},
  volume = {34},
  number = {2},
  pages = {672--689},
  year = {2022},
}

@incollection{liberti2009computational,
  title = {Reformulations in mathematical programming: {A} computational approach},
  author = {Liberti, L. and Cafieri, S. and Tarissan, F.},
  booktitle = {Foundations of Computational Intelligence Volume 3: Global Optimization},
  editor = {A. Abraham and A.-E. Hassanien and P. Siarry and A. Engelbrecht},
  series = {Studies in Computational Intelligence},
  volume = {203},
  pages = {153--234},
  year = {2009},
  publisher = {Springer},
}

@inproceedings{grant2008graph,
  title={Graph implementations for nonsmooth convex programs},
  author={Grant, M. C. and Boyd, S. P.},
  booktitle={Recent Advances in Learning and Control},
  editor={Blondel, V. D. and Boyd, S. P. and Kimura, H.},
  year={2008},
  pages={95--110},
  publisher={Springer}
}

@article{schaller2022embedded,
  title={Embedded code generation with {CVXPY}},
  author={Schaller, M. and Banjac, G. and Diamond, S. and Agrawal, A. and Stellato, B. and Boyd, S.},
  journal={IEEE Control Systems Letters},
  volume={6},
  pages={2653--2658},
  year={2022},
  publisher={IEEE}
}

@article{zhu2026generation,
  title = {Generation of custom solvers in {R}ust for convex optimization},
  author = {H. Zhu and J. Boedecker},
  journal={arXiv},
  volume={2609.13875},
  year = {2026}
}

@article{robbins2026flare,
  title = {{FLARE}: {V}erifying {MILP} Reformulations with {LLM}-Based Theorem Proving},
  author = {Robbins, H. and Lawless, C. and Udell, M. and Vitercik, E.},
  year = {2026},
  journal = {arXiv},
  volume = {2608.25220}
}

@inproceedings{bhattacharyya2026sover,
  title = {{SOVER}: {F}ormal Certification of Optimization Reformulations via {LLM}-Assisted {SMT} Verification},
  author = {Bhattacharyya, S. and Baranwal, M.},
  booktitle = {Findings of the {A}ssociation for {C}omputational {L}inguistics: {EMNLP} 2026},
  editor = {Lee, H.-Y. and Dev, S. and Li, J. and Elliott, D.},
  pages = {40213--40230},
  year = {2026},
  publisher = {Association for Computational Linguistics},
}

@article{shi2026automated,
  title={Automated data to model transformation for constraint programming with {AI}},
  author={Shi, Z. and Huang, J. and Li, X. and Zhang, H. and Peng, M. and Yang, X. and Liu, Q. and Su, S. and Zhang, C. and Li, P. and Gao, L.},
  journal={Nature Communications},
  year={2026},
  publisher={Nature},
  doi={10.1038/s41467-026-78715-2}
}

@inproceedings{ahmaditeshnizi2024optimus,
  title = {{OptiMUS}: {S}calable Optimization Modeling with ({MI}){LP} Solvers and Large Language Models},
  author = {Ahmaditeshnizi, A. and Gao, W. and Udell, M.},
  booktitle = {Proceedings of the 41st International Conference on Machine Learning},
  series = {Proceedings of Machine Learning Research},
  editor = 	 {Salakhutdinov, R. and Kolter, Z. and Heller, K. and Weller, A. and Oliver, N. and Scarlett, J. and Berkenkamp, F.},
  volume = {235},
  pages = {577--596},
  year = {2024},
  publisher = {PMLR}
}

@inproceedings{astorga2025autoformulation,
  title = {Autoformulation of Mathematical Optimization Models Using {LLM}s},
  author = {Astorga, N. and Liu, T. and Xiao, Y. and {van der Schaar}, M.},
  booktitle = {Proceedings of the 42nd International Conference on Machine Learning},
  series = {Proceedings of Machine Learning Research},
  editor = 	 {Singh, A. and Fazel, M. and Hsu, D. and {Lacoste-Julien}, S. and Berkenkamp, F. and Maharaj, T. and Wagstaff, K. and Zhu, J.},
  volume = {267},
  pages = {1864--1886},
  year = {2025},
  publisher = {PMLR}
}

@inproceedings{danzinger2026suggestions,
  title = {From {LLM} Suggestions to {Lean} Proofs: {V}erified Redundant Constraints for {MiniZinc}},
  author = {Danzinger, P. and Musliu, N.},
  booktitle = {32nd International Conference on Principles and Practice of Constraint Programming},
  series = {Leibniz International Proceedings in Informatics},
  volume = {379},
  pages = {17:1--17:19},
  editor = {Beldiceanu, N.},
  publisher = {Schloss Dagstuhl -- Leibniz-Zentrum f{\"u}r Informatik},
  year = {2026},
}

@article{cederberg2026disciplined,
  title={Disciplined nonlinear programming},
  author={Cederberg, D. and Zhang, W. and Nobel, P. and Boyd, S.},
  journal={arXiv},
  volume = {2606.02896},
  year={2026}
}

@incollection{grant2006disciplined,
  title = {Disciplined convex programming},
  author = {Grant, M. and Boyd, S. and Ye, Y.},
  booktitle = {Global Optimization: From Theory to Implementation},
  editor = {Liberti, L. and Maculan, N.},
  series = {Nonconvex Optimization and Its Applications},
  pages = {155--210},
  year = {2006},
  publisher = {Springer}
}

@article{diamond2016cvxpy,
  title = {{CVXPY}: {A} {Python}-Embedded Modeling Language for Convex Optimization},
  author = {Diamond, S. and Boyd, S.},
  journal = {Journal of Machine Learning Research},
  volume = {17},
  number = {83},
  pages = {1--5},
  year = {2016}
}

@inproceedings{bentkamp2023verified,
  title = {Verified reductions for optimization},
  author = {Bentkamp, A. and {Fern{\'a}ndez Mir}, R. and Avigad, J.},
  booktitle = {Tools and Algorithms for the Construction and Analysis of Systems},
  editor = {Sankaranarayanan, S. and Sharygina, N.},
  series = {Lecture Notes in Computer Science},
  volume = {13994},
  pages = {74--92},
  year = {2023},
  publisher = {Springer}
}

@inproceedings{fernandez2024transforming,
  title = {Transforming Optimization Problems into Disciplined Convex Programming Form},
  author = {{Fern{\'a}ndez Mir}, R. and Jackson, P. B. and Bhat, S. and Goens, A. and Grosser, T.},
  booktitle = {Intelligent Computer Mathematics},
  editor = {Kohlhase, A. and Kov{\'a}cs, L.},
  series = {Lecture Notes in Computer Science},
  volume = {14960},
  pages = {183--202},
  year = {2024},
  publisher = {Springer}
}

@article{manrique2026leancsp,
  title = {{LeanCSP}: {A} Framework for Certifying Constraint Reformulation and Solving in {Lean}},
  author = {Manrique, P. and Szeider, S.},
  journal = {arXiv},
  volume = {2607.28459},
  year = {2026}
}

@article{zhu2026disciplined,
  title={Disciplined Bilevel Programming},
  author={Zhu, H. and Boedecker, J.},
  journal={arXiv},
  volume={2609.00644},
  year={2026}
}

@article{zhang2026cvxpy,
  title={{CVXPY} 1.9: {R}ecent Advances in Optimization Modeling Software},
  author={Zhang, W. and Nobel, P. and Jeendgar, A. and Murray, R. and Schiele, P. and Diamond, S.},
  journal={arXiv},
  volume={2606.14891},
  year={2026}
}

\end{document}